\documentclass[a4paper,11pt,reqno]{amsart}
\usepackage[T1]{fontenc}
\usepackage{amsmath,amssymb,amsthm}
\usepackage{microtype}
\usepackage{hyperref}
\makeatletter
\IfFileExists{jesse-layout.sty}{\usepackage{jesse-layout}}{%

\RequirePackage{etoolbox}
\RequirePackage{needspace}

\setlength{\textwidth}{460pt}
\setlength{\textheight}{660pt}
\setlength{\oddsidemargin}{0pt}
\setlength{\evensidemargin}{0pt}
\setlength{\topmargin}{-4.5pt}
\setlength{\headheight}{8pt}
\setlength{\headsep}{26pt}
\setlength{\footskip}{12pt}

\setlength{\normalparindent}{0pt}
\setlength{\parindent}{0pt}
\setlength{\parskip}{5pt plus 1pt minus 1pt}

\setlength{\emergencystretch}{2em}
\AtBeginDocument{%
  \pagestyle{headings}%
  \@ifpackageloaded{hyperref}{\hypersetup{hidelinks}}{}%
}

\BeforeBeginEnvironment{proposition}{\Needspace{7\baselineskip}}

\AtBeginEnvironment{thebibliography}{}
}
\makeatother
\hypersetup{pdftitle={Solid group von Neumann algebras beyond biexactness},pdfauthor={Yanyu Wang}}
\newtheorem{theorem}{Theorem}[section]
\newtheorem{proposition}[theorem]{Proposition}
\newtheorem{corollary}[theorem]{Corollary}
\theoremstyle{definition}

\theoremstyle{remark}
\newtheorem{remark}[theorem]{Remark}
\numberwithin{equation}{section}

\DeclareMathOperator{\girth}{girth}
\DeclareMathOperator{\diam}{diam}
\newcommand{\Z}{\mathbb Z}

\title[Solid group von Neumann algebras beyond biexactness]{Solid group von Neumann algebras beyond biexactness}
\author{Yanyu Wang}
\address{Department of Mathematics, Vanderbilt University, 1326 Stevenson
Center, Nashville, TN 37240, USA}
\email{yanyu.wang@vanderbilt.edu}
\date{}
\begin{document}

\begin{abstract}
We construct finitely generated nonexact groups with solid group von
Neumann algebras, using the Magnus embedding and Chifan--Ioana's theorem
on Bernoulli crossed products.
We also construct finitely generated exact, non-biexact groups with
solid group von Neumann algebras as finite-lamp generalized wreath
products over hyperbolic groups.
For generalized wreath products over finitely generated
groups, we characterize relative biexactness by uniform local amenability
of the associated Schreier graph and amenability of stabilizers at infinity.
\end{abstract}
\maketitle

\section{Introduction}

A finite von Neumann algebra $M$ is \emph{solid} if $A'\cap M$ is amenable for every diffuse von Neumann subalgebra $A\subset M$. Ozawa proved that $L(G)$ is solid whenever $G$ is biexact, in particular when $G$ is hyperbolic \cite{OzawaSolid,OzawaKurosh}. Ding and Peterson introduced biexactness for von Neumann algebras and constructed solid, non-biexact von Neumann algebras using Gaussian actions \cite[Corollary~8.8 and Theorem~8.9]{DingPeterson}. The question whether a non-biexact group can have a solid group von Neumann algebra appears in Peterson's ICM survey \cite[Section~4.1, p.~761]{PetersonICM} and in \cite[Introduction]{BGO}. We construct exact examples as generalized wreath products and nonexact examples as quotients of free groups.

\begin{theorem}\label{thm:main}
For every non-elementary ICC hyperbolic group $G$, there is an infinite-index malnormal subgroup $H<G$ such that the group
\[
\Gamma=(\mathbb Z/2\mathbb Z)^{(G/H)}\rtimes G
\]
 is finitely generated and exact, while $L(\Gamma)$ is a solid, non-biexact $\mathrm{II}_1$ factor.
\end{theorem}

Solidity follows from Drimbe's coinduction theorem \cite[Theorem~C]{Drimbe}. The obstruction to biexactness comes from the geometry of the Schreier graph.

\begin{theorem}\label{thm:biexact-criterion}
Let $G$ be a finitely generated group with a finite symmetric generating set $S$, let $I$ be a countable infinite $G$-set, and let $K$ be a nontrivial finite group. Put
\[
W=K^{(I)}\rtimes G,\qquad X=\operatorname{Sch}(I,S),\qquad
\partial_\beta I=\beta I\setminus I.
\]
The following conditions are equivalent:
\begin{enumerate}
\item $W$ is biexact relative to $G$;
\item $G\curvearrowright\partial_\beta I$ is topologically amenable;
\item $X$ is uniformly locally amenable and $G_\omega$ is amenable for every $\omega\in\partial_\beta I$;
\item $X$ has Yu's property A and $G_\omega$ is amenable for every $\omega\in\partial_\beta I$.
\end{enumerate}
Here $G_\omega=\{g\in G:g\omega=\omega\}$.
\end{theorem}

If $I=G/H$ and $H$ is malnormal, every nonidentity element fixes at most one coset, so the boundary action is free. For $H$ of infinite index, Theorem~\ref{thm:biexact-criterion} therefore identifies relative biexactness with property A, or equivalently uniform local amenability, of the Schreier graph. If $G$ is also biexact, the same graph condition characterizes biexactness of $W$ by \cite[Section~3]{OzawaExample} (see also \cite[Corollary~4.6]{Deprez}). Compare this result with \cite[Theorem~4.7]{Deprez} when the lamp group is infinite amenable, we get the following corollary.

\begin{corollary}\label{cor:lamps}
Let $G$ be a finitely generated group, let $I$ be a countable infinite $G$-set, and let $K$ be a nontrivial countable group. Put $W=K^{(I)}\rtimes G$.
\begin{enumerate}
\item If $K$ is finite, then $W$ is biexact if and only if $G$ is biexact and $G\curvearrowright\partial_\beta I$ is topologically amenable.
\item If $K$ is infinite amenable, then $W$ is biexact if and only if $G$ is biexact and $G_x$ is amenable for every $x\in I$.
\item If $K$ is nonamenable, then $L(W)$ is not solid. In particular, $W$ is not biexact.
\end{enumerate}
\end{corollary}

Our second construction gives nonexact groups with solid group von Neumann algebras.

\begin{theorem}\label{thm:nonexact}
Suppose $\Sigma$ is a finitely generated nonexact group with $d$ generators, write $\Sigma=F_d/R$ and $\Gamma=F_d/[R,R]$. Then $\Gamma$ is not exact but $L(\Gamma)$ is a solid $\mathrm{II}_1$ factor.
\end{theorem}

The key ingredient in the theorem is the Magnus embedding, which helps us realize $\Gamma$ as a subgroup of
$\mathbb Z^d\wr\Sigma$. We combine this embedding
with Chifan--Ioana's \cite[Theorem~2(i)]{ChifanIoana} to prove solidity.

\medskip
\noindent\textbf{AI use statement.}
The initial example of a non-biexact group with a solid group von Neumann algebra, built from a family of expander graphs, was found primarily by GPT-6.0 Pro. At first, the author found the mechanism behind this construction difficult to understand. Through repeated discussions with GPT-6.0 Astra about why the example fails to be biexact, the author was led to formulate Theorem~\ref{thm:biexact-criterion} and to develop the simpler generalized wreath product example of Theorem~\ref{thm:main}.

The author next studied Drimbe's proof of solidity \cite[Theorem~C]{Drimbe}, again through discussions with GPT-6.0 Astra, and this led the author back to \cite{ChifanIoana}.

The author then asked whether a nonexact group could have a solid group von Neumann algebra. After receiving the draft and the preceding discussion with GPT-6.0 Astra, GPT-6.0 Pro proposed the construction underlying Theorem~\ref{thm:nonexact}. The solidity argument is presented as a direct application of Chifan--Ioana's theorem \cite[Theorem~2(i)]{ChifanIoana}.

The author reorganized, revised, and checked all of the resulting material. All mathematical statements, proofs, references, and final editorial decisions remain the sole responsibility of the author.

\medskip
\noindent\textbf{Acknowledgements.}
We thank Changying Ding for suggesting this problem and for many helpful discussions.  We thank Jesse Peterson for many insightful conversations, suggestions, and many valuable comments on many earlier versions of this paper. We thank Ionut Chifan for helpful comments on an earlier draft.

\section{A relative biexactness criterion}\label{sec:criterion}

Let $G$ be a finitely generated group with a finite symmetric generating set $S$. An action $G\curvearrowright Y$ on a compact Hausdorff space is \emph{topologically amenable} if, for every $\varepsilon>0$, there are a finite set $F\subset G$ and a continuous map $m:Y\to\operatorname{Prob}(F)$ such that
\[
\sup_{y\in Y}\|m(sy)-sm(y)\|_1<\varepsilon\qquad(s\in S).
\]
This is equivalent to the usual definition by compactness and telescoping along words in $S$; see \cite[Section~4]{OzawaKurosh}. For a discrete $G$-set $I$, put $\partial_\beta I=\beta I\setminus I$. The action extends to $\beta I$ and preserves $\partial_\beta I$.

The following finite-support criterion is closely related to Ozawa's
characterization of amenability on Stone--\v{C}ech remainders for exact
groups \cite[Proposition~4.1]{OzawaKurosh}.
We include a direct proof that does not require exactness.

\begin{proposition}\label{prop:amenability-discrete}
Let $I$ be a countable discrete $G$-set. The action $G\curvearrowright\partial_\beta I$ is topologically amenable if and only if, for every $\varepsilon>0$, there are finite sets $F\subset G$, $E\subset I$, and probabilities $m_x\in\operatorname{Prob}(F)$, $x\in I$, such that
\[
\|m_{sx}-sm_x\|_1<\varepsilon\qquad(s\in S,\ x\notin E).
\]
\end{proposition}

\begin{proof}
Fix $\varepsilon>0$. Suppose that the boundary action is amenable,
and choose a continuous map
$m:\partial_\beta I\to\operatorname{Prob}(F)$ with errors less than
$\varepsilon$. Coordinatewise Tietze extension and normalization
near the boundary, followed by arbitrary choices on the remaining
finite set, give a continuous extension
$\widetilde m:\beta I\to\operatorname{Prob}(F)$.

For $s\in S$, the function
\[
d_s(\xi)=\|\widetilde m(s\xi)-s\widetilde m(\xi)\|_1
\]
is continuous and less than $\varepsilon$ on the boundary.
Thus $\{x\in I:d_s(x)\geq\varepsilon\}$ is finite. Taking the union over $s\in S$ gives $E$.

Conversely, since $\operatorname{Prob}(F)$ is compact,
we have a continuous extension
$\widetilde m:\beta I\to\operatorname{Prob}(F)$. For every free
ultrafilter $\omega$,
\[
\|\widetilde m(s\omega)-s\widetilde m(\omega)\|_1
=\lim_{x\to\omega}\|m_{sx}-sm_x\|_1
\leq\varepsilon,
\]
since $I\setminus E\in\omega$. Restriction to the boundary proves
amenability.
\end{proof}
Write $X=\operatorname{Sch}(I,S)$ for the graph with vertices $x\in I$ and edges $x\xrightarrow{s}sx$, $s\in S$. 

For a graph $Y$, write $V(Y)$ and $E(Y)$ for its vertex and edge sets, and $\partial_Y^e U$ for the edges with exactly one endpoint in $U\subset V(Y)$.

A bounded-degree graph $X$ has \emph{property A} if, for every $\varepsilon>0$, there are $R<\infty$ and $\nu_x\in\operatorname{Prob}(V(X))$ supported in $B_R(x)$ such that $\|\nu_x-\nu_y\|_1<\varepsilon$ on every edge. It is \emph{uniformly locally amenable} if, for every $\varepsilon>0$, there is $M<\infty$ such that every nonempty finite induced subgraph $Y\subset X$ contains a set $U$ satisfying
\[
0<|U|\leq M,\qquad |\partial_Y^e U|<\varepsilon|U|.
\]

\begin{proposition}\label{prop:graph-criterion}
Let $I$ be a countable $G$-set and put $X=\operatorname{Sch}(I,S)$. The following conditions are equivalent:
\begin{enumerate}
\item $G\curvearrowright\partial_\beta I$ is topologically amenable;
\item $X$ is uniformly locally amenable and every $G_\omega$, $\omega\in\partial_\beta I$, is amenable;
\item $X$ has property A and every $G_\omega$, $\omega\in\partial_\beta I$, is amenable.
\end{enumerate}
\end{proposition}

The equivalence between property A and uniform local amenability follows from Brodzki--Niblo--\v Spakula--Willett--Wright \cite[Proposition~3.2 and Lemma~2.7]{BNSWW} and Elek \cite[Theorem~1]{Elek}. When the boundary action is free, the equivalence between property A and topological amenability of the boundary action follows from the groupoid descriptions in \cite[Theorem~5.3]{STY}, \cite[Theorem~3.14(1)]{AlekseevBiz}, and \cite[Proposition~2.5]{FinnSellWright}. We give direct proofs of \textup{(1)}$\Rightarrow$\textup{(2)}, since its contrapositive is used in our construction, and \textup{(3)}$\Rightarrow$\textup{(1)}, avoiding groupoid machinery.

\begin{proof}
Put $d=|S|$ and write $B_R(G)$ for the word balls associated with $S$.

\textup{(1)}$\Rightarrow$\textup{(2)}. Evaluating amenability maps at $\omega$ gives almost $G_\omega$-invariant probabilities on $G$. Pushing them along a left $G_\omega$-equivariant map $G\to G_\omega$ proves that $G_\omega$ is amenable.

Fix $\varepsilon>0$ and put $\delta=\varepsilon/(2d)$. Proposition~\ref{prop:amenability-discrete} gives finite sets $F\subset G$, $E\subset I$, and probabilities $m_x\in\operatorname{Prob}(F)$ with equivariance errors less than $\delta$ outside $E$. Choose $R$ with $F\subset B_R(G)$ and set
\[
\nu_x=\sum_{h\in F}m_x(h)\delta_{h^{-1}x}.
\]
These probabilities are supported in $B_R(x)$, and pushforward under $h\mapsto h^{-1}sx$ gives
\[
\|\nu_{sx}-\nu_x\|_1\leq\|m_{sx}-sm_x\|_1<\delta
\qquad(s\in S,\ x\notin E).
\]
Choose an integer $N>4d|E|/\varepsilon$ and set $M=\max\{N,|B_R(G)|\}$.
Let $Y\subset X$ be a nonempty finite induced subgraph. If $|V(Y)|\leq N$, take $U=V(Y)$. Otherwise, at most $d|E|$ edges of $Y$ meet $E$, each contributing at most $2$ to the variation. Hence
\[
\sum_{\{x,y\}\in E(Y)}\|\nu_x-\nu_y\|_1
\leq d\delta|V(Y)|+2d|E|<\varepsilon|V(Y)|.
\]
Since $\sum_z\sum_{x\in V(Y)}\nu_x(z)=|V(Y)|$, some $z\in I$ gives a nonzero function $f(x)=\nu_x(z)$ on $V(Y)$ such that
\[
\sum_{\{x,y\}\in E(Y)}|f(x)-f(y)|
<\varepsilon\sum_{x\in V(Y)}f(x).
\]
Define $U_t=\{x\in V(Y):f(x)>t\}$, then
\[
\int_0^\infty|\partial_Y^e U_t|\,dt
=\sum_{\{x,y\}\in E(Y)}|f(x)-f(y)|,
\qquad
\int_0^\infty|U_t|\,dt=\sum_{x\in V(Y)}f(x)
\]
give a nonempty $U_t$ with $|\partial_Y^e U_t|<\varepsilon|U_t|$. Since $U_t\subset B_R(z)$, we have $|U_t|\leq|B_R(G)|\leq M$.

\textup{(2)}$\Rightarrow$\textup{(3)}. This is the main theorem in \cite{Elek}.

\textup{(3)}$\Rightarrow$\textup{(1)}.
Fix \(\varepsilon>0\) and put
\(\delta=\varepsilon/4\). Choose \(R\) and probabilities
\(\nu_x\in\operatorname{Prob}(I)\), \(x\in I\), such that
\[
    \operatorname{supp}\nu_x\subseteq B_R(x)
    \qquad\text{and}\qquad
    \|\nu_{sx}-\nu_x\|_1<\delta
    \quad (x\in I,\ s\in S).
\]
Whenever \(d(x,z)\le R+1\), choose \(t_{x,z}\in B_{R+1}(G)\)
such that \(t_{x,z}z=x\). Put
\[
    T=B_{2R+3}(G),\qquad
    P_z=T\cap G_z,\qquad
    D=\{z\in I:\langle P_z\rangle\text{ is nonamenable}\}.
\]

The set \(D\) is finite. Indeed, if \(D\) were infinite, the
finiteness of \(T\) would give a subset \(P\subseteq T\) for which
\(A=\{z\in D:P_z=P\}\) is infinite. The nonamenable subgroup
\(\langle P\rangle\) fixes \(A\) pointwise and hence fixes its closure
in \(\beta I\) pointwise. Thus
\(\langle P\rangle\le G_\omega\) for some ultrafilter $\omega$, contradicting the amenability of
\(G_\omega\).

For each \(P\in\{P_z:z\in I\}\) such that \(\langle P\rangle\) is
amenable, choose a finitely supported probability
\(\rho_P\in\operatorname{Prob}(\langle P\rangle)\) satisfying
\[
    \|a\rho_P-\rho_P\|_1<\delta
    \qquad (a\in P).
\]
If \(\langle P\rangle\) is nonamenable, put \(\rho_P=\delta_e\).
Define
\[
    m_x=\sum_{z\in\operatorname{supp}\nu_x}
        \nu_x(z)t_{x,z}\rho_{P_z}.
\]
Since \(P_z\) are subsets of a finite set $T$, the set
\[
    F=B_{R+1}(G)
      \Bigl(\bigcup_{z\in I}\operatorname{supp}\rho_{P_z}\Bigr)
\]
is finite and contains \(\operatorname{supp}m_x\) for every \(x\in I\).

Let \(E\) be the \((R+1)\)-neighborhood of \(D\). For \(s\in S\),
\(x\notin E\), and \(z\in\operatorname{supp}\nu_x\), we have \(z\notin D\)
and \(d(sx,z)\le R+1\). The element \(t_{sx,z}^{-1}s t_{x,z}\) fixes
\(z\) and has word length at most \(2R+3\), hence
\[
    t_{sx,z}^{-1}s t_{x,z}\in T\cap G_z=P_z.
\]
By the choice of \(\rho_{P_z}\), this gives
\[
    \|t_{sx,z}\rho_{P_z}-s t_{x,z}\rho_{P_z}\|_1
    =\|\rho_{P_z}-t_{sx,z}^{-1}s t_{x,z}\rho_{P_z}\|_1
    <\delta.
\]
Consequently,
\[
\begin{aligned}
    \|m_{sx}-s m_x\|_1
    &\le \|\nu_{sx}-\nu_x\|_1\\
    &\quad+\sum_{z\in\operatorname{supp}\nu_x}
        \nu_x(z)\,
        \|t_{sx,z}\rho_{P_z}-s t_{x,z}\rho_{P_z}\|_1\\
    &<2\delta<\varepsilon.
\end{aligned}
\]
Proposition~2.1 now applies.
\end{proof}

We now recall relative biexactness. For a countable group $\Gamma$ and a subgroup $\Lambda<\Gamma$, a set is \emph{$\Lambda$-small} if it is contained in a finite union of sets $u\Lambda v$, $u,v\in\Gamma$. Write $z\to\infty/\Lambda$ for escape from all such sets. We call $\Gamma$ \emph{biexact relative to $\Lambda$} if it is exact and there is a map $\Omega:\Gamma\to\operatorname{Prob}(\Gamma)$ such that
\[
\|\Omega(uzv)-u\Omega(z)\|_1\longrightarrow0
\qquad(z\to\infty/\Lambda,\ u,v\in\Gamma).
\]
Let $c_0(\Gamma;\Lambda)$ be the ideal of bounded functions such that \(\lim_{z\to\infty/\Lambda}f(z)=0\), and put
\[
\partial_\Lambda\Gamma
=\operatorname{Spec}\bigl(\ell^\infty(\Gamma)/c_0(\Gamma;\Lambda)\bigr)
\subset\beta\Gamma.
\]
The boundary formulation is exactness of $\Gamma$ together with topological amenability of
\[
\Gamma\times\Gamma\curvearrowright\partial_\Lambda\Gamma,
\qquad (u,v)\cdot z=uzv^{-1};
\]
see \cite[Proposition~15.2.3]{BrownOzawa}; see also \cite[Section~4]{Sako}. When this boundary is nonempty, its amenability already implies exactness.

\begin{proof}[Proof of Theorem~\ref{thm:biexact-criterion}]
Put $B=K^{(I)}$ and let $\pi:W\to G$ be the quotient map.
Since $B$ is locally finite, it is amenable.
Proposition~\ref{prop:graph-criterion} gives the equivalence of
\textup{(2)}--\textup{(4)}.

Assume \textup{(1)}. Fix $k\ne e$ in $K$ and let $j(x)$ be the
configuration equal to $k$ at $x$ and to $e$ elsewhere.
The injective map $j:I\to B$ induces an embedding $\beta I\to\beta W$.
Since every $G$-small set meets $B$ finitely, its restriction gives an embedding $\bar j:\partial_\beta I\hookrightarrow\partial_GW$.
Moreover, $j(gx)=gj(x)g^{-1}$.

Restrict the action first to $\Delta G=\{(g,g):g\in G\}$ and then to its invariant subspace $\bar j(\partial_\beta I)$. Under $\bar j$, this is the boundary action of $G$, proving \textup{(2)}.

Assume \textup{(2)}. We construct a continuous
$(\pi\times\pi)$-equivariant map
\[
\Phi:\partial_GW\longrightarrow
\operatorname{Prob}(\partial_\beta I)^2.
\]
Choose a proper function $\ell:I\to[1,\infty)$ satisfying
$|\ell(sx)-\ell(x)|\leq1$ for $s\in S$. For $w=(b,g)$, put
\[
r_g(x)=\min\{\ell(x),\ell(g^{-1}x)\},\qquad
\eta(w)=\sum_{x\in\operatorname{supp}b}r_g(x)\delta_x.
\]
Fix \(a\in K^{(I)}\) and put \(u=(a,e_G)\) and
\(A=\operatorname{supp}a\). For \(w=(b,g)\), left multiplication by
\(u\) can change the lamp support only on \(A\), and right
multiplication by \(u\) only on \(gA\). By the definition of \(r_g\),
\[
\begin{aligned}
    \|\eta(uw)-\eta(w)\|_1
    &\le \sum_{x\in A} r_g(x)
     \le \sum_{x\in A}\ell(x),\\
    \|\eta(wu)-\eta(w)\|_1
    &\le \sum_{x\in A} r_g(gx)
     \le \sum_{x\in A}\ell(x).
\end{aligned}
\]

For $D_R=\{x:\ell(x)\leq R\}$, we have
\[
\{w:\|\eta(w)\|_1\leq R\}
\subset\bigcup_{a,c\in K^{D_R}}aGc,
\qquad
\frac{|\operatorname{supp}b|}{\|\eta(w)\|_1}
\leq\frac{2|D_R|}{\|\eta(w)\|_1}+\frac1R.
\]
Indeed, $r_g(x)\leq R$ implies $x\in D_R\cup gD_R$.
Since $K^{D_R}$ is finite, these estimates give
\[
\|\eta(w)\|_1\to\infty,\qquad
\frac{|\operatorname{supp}b|}{\|\eta(w)\|_1}\to0
\qquad(w\to\infty/G).
\]

Define \(\kappa(w)=\eta(w)/\|\eta(w)\|_1\) for \(w\notin G\), and set
\(\kappa(w)=0\) for \(w\in G\). Write \(w=(b,g)\), \(p=(a,h)\),
and \(q=(c,k)\). We have
\(
    pwq^{-1}=a(hwk^{-1})c^{-1}\), and \(
    hwk^{-1}=(h\cdot b,hgk^{-1}).
\)

The measures \(\eta(hwk^{-1})\) and \(h\eta(w)\) both have support
\(h\operatorname{supp}b\). Since
\(\lvert\ell(ty)-\ell(y)\rvert\le |t|_S\) for \(t\in G\) and \(y\in I\),
for \(x\in\operatorname{supp}b\), we have
\[
\begin{aligned}
    |r_{hgk^{-1}}(hx)-r_g(x)|
    &= \bigl|\min\{\ell(hx),\ell(kg^{-1}x)\}
             -\min\{\ell(x),\ell(g^{-1}x)\}\bigr|\\
    &\le |h|_S+|k|_S.
\end{aligned}
\]

For \(d\in K^{(I)}\), put
\(L(d)=\sum_{x\in\operatorname{supp}d}\ell(x)\) and $v=hwk^{-1}$. We get
\[
\begin{aligned}
    \|\eta(pwq^{-1})-\pi(p)\eta(w)\|_1
    &\le \|\eta(avc^{-1})-\eta(vc^{-1})\|_1
       +\|\eta(vc^{-1})-\eta(v)\|_1
       +\|\eta(v)-h\eta(w)\|_1\\
    &\le L(a)+L(c) + (|h|_S+|k|_S)|\operatorname{supp}b|\\
    &\le C_{p,q}\bigl(1+|\operatorname{supp}b|\bigr),
\end{aligned}
\]
where \(C_{p,q}=L(a)+L(c)+|h|_S+|k|_S\).

As \(w\) tends to a point of \(\partial_G W\), we have
\(\|\eta(w)\|_1\to\infty\) and
\(|\operatorname{supp}b|/\|\eta(w)\|_1\to 0\).
Normalization therefore gives
\begin{equation}\label{eq:kappa-equivariance}
    \|\kappa(pwq^{-1})-\pi(p)\kappa(w)\|_1
    \le \frac{2C_{p,q}(1+|\operatorname{supp}b|)}{\|\eta(w)\|_1}
    \longrightarrow 0.
\end{equation}
For each finite \(F\subseteq I\), notice that \(r_g(x)\le\ell(x)\), hence
\begin{equation}\label{eq:kappa-finite-set}
    \kappa(w)(F)
    \le \frac{\sum_{x\in F}\ell(x)}{\|\eta(w)\|_1}
    \longrightarrow 0.
\end{equation}

Extend the map
\(w\mapsto(\kappa(w),\kappa(w^{-1}))\) continuously to
\(\beta W\). Let \(\Phi\) be its restriction to \(\partial_G W\).
Then by \eqref{eq:kappa-finite-set}, we know
\(\Phi(\partial_G W)\subseteq\operatorname{Prob}(\partial_\beta I)^2\).
Also, \eqref{eq:kappa-equivariance} gives
\((\pi\times\pi)\)-equivariance.

Since $G\curvearrowright \partial_\beta I$ is amenable, by \cite[Exercise~15.2.1]{BrownOzawa},
$G\curvearrowright\operatorname{Prob}(\partial_\beta I)$ is amenable.
Taking tensor products gives amenability of
$G\times G\curvearrowright\operatorname{Prob}(\partial_\beta I)^2$.
Since $\pi\times\pi$ has amenable kernel $B\times B$, the induced
$W\times W$-action on this space is amenable by
\cite[Proposition~11]{OzawaBoundary}.
Pulling amenability maps back along $\Phi$ proves amenability of $W\times W\curvearrowright\partial_GW$.
\end{proof}
For a semidirect product $\Gamma=B\rtimes G$ with $B$ amenable, suppose that $\Gamma$ is biexact relative to $G$. Let $\Omega:\Gamma\to\operatorname{Prob}(\Gamma)$ be a relative biexactness map and let $\pi:\Gamma\to G$ be the quotient map. It is easy to see that $\mu(b)=\pi_*\Omega(b)$ satisfies the two asymptotic conditions of Ozawa's criterion \cite[Section~3]{OzawaExample} (see also \cite[Corollary~4.6]{Deprez}). Thus $\Gamma$ is biexact if and only if $G$ is biexact. 

For an infinite-index malnormal subgroup $H<G$, malnormality makes the boundary stabilizers trivial. Theorem~\ref{thm:biexact-criterion} and the preceding observation give
\[
K^{(G/H)}\rtimes G\text{ is biexact}
\quad\Longleftrightarrow\quad
G\text{ is biexact and }\operatorname{Sch}(G/H,S)\text{ is uniformly locally amenable}.
\]

\section{Exact non-biexact examples}\label{sec:subgroups}

We construct a reduced labelled graph whose completion is a Schreier graph. Uniqueness of long labelled paths will give malnormality, while finite regular subgraphs of increasing girth will obstruct uniform local amenability.

We use the labelled-graph description of free-group subgroups \cite[Definitions~2.1--2.3 and Section~5]{KapovichMyasnikov}. For a finite set $B$, a $B$-labelled graph has oriented-edge labels in $B^{\pm1}$, with inverse labels on reversed edges. It is \emph{folded}, or \emph{reduced}, if outgoing edges at each vertex have distinct labels, and \emph{complete} if each label occurs exactly once among the outgoing edges at each vertex. A path $p$ has length $|p|$, and it is \emph{nonbacktracking} if no edge is immediately followed by its reverse. For a connected labelled graph $(D,o)$, write $\ell(p)$ for the label of a path, viewed as an element of $F(B)$, and put
\[
H(D,o)=\{\ell(p):p\text{ is a closed path in }D\text{ based at }o\}\leq F(B).
\]
In a reduced graph, a path is determined by its starting vertex and its label, and it is nonbacktracking if and only if its label is a reduced word.
When $D$ is reduced, we can complete $D$ by repeatedly filling each missing outgoing label with an edge to a new vertex. Only trees are attached, $H(D,o)=H(\widehat D,o)$. Word-reading gives a transitive right $F(B)$-action $x\mapsto x\cdot g$ on the vertices of $\widehat D$ with stabilizer $H(D,o)$, so we can identify $\widehat D$ with the right Schreier graph of $H(D,o)$. Its underlying graph is $\operatorname{Sch}(F(B)/H(D,o),B^{\pm1})$, via $Hg\mapsto g^{-1}H$. Since $g$ fixes $o\cdot w$ if and only if $wgw^{-1}\in H(D,o)$, the subgroup $H(D,o)$ is malnormal if and only if every nontrivial element of $F(B)$ fixes at most one vertex of $\widehat D$.

Let $(X_k,o_k)_{k\geq1}$ be pairwise disjoint finite connected graphs, with reduced labellings by $\mathcal A^{\pm1}$ for a finite nonempty set $\mathcal A$. Put $F_n=F(\mathcal A)*\langle t\rangle$ and $S=(\mathcal A\cup\{t\})^{\pm1}$. Form $C$ from $\bigsqcup_kX_k$ by adjoining a new vertex $o_0$ and the ray $o_0\xrightarrow{t}o_1\xrightarrow{t}o_2\xrightarrow{t}\cdots$ through the base vertices $o_k$, and write $e_k$ for its edge from $o_{k-1}$ to $o_k$. Thus the $X_k$ are joined only through the ray, and the edges of $C$ labelled by $\mathcal A^{\pm1}$ are exactly those of the $X_k$. The labelling of $C$ is still reduced, since at $o_k$ the ray adds only the outgoing labels $t$ and $t^{-1}$, which do not occur in $X_k$. Define
\begin{equation}\label{eq:subgroup-definition}
H=H(C,o_0)<F_n.
\end{equation}

Let $\widehat C$ be the completion of $C$, identified with the right Schreier graph of $H$.

Write $g_k=\girth(X_k)$. We require the following uniqueness of nonbacktracking paths, including their starting vertices:
\begin{equation}\label{eq:unique-path}
\left.
\begin{gathered}
p\text{ lies in }X_k,\quad |p|\geq g_k/6,\quad q\text{ lies in }\bigsqcup_mX_m,\\
\ell(p)=\ell(q)
\end{gathered}\right\}\quad\Longrightarrow\quad p=q.
\end{equation}

\begin{proposition}\label{prop:subgroup}
For the subgroup $H$ defined in \eqref{eq:subgroup-definition}, $[F_n:H]=\infty$, and $\operatorname{Sch}(F_n/H,S)$, with $S=(\mathcal A\cup\{t\})^{\pm1}$, contains the $X_k$ as subgraphs. If \eqref{eq:unique-path} holds, then $H$ is malnormal in $F_n$.
\end{proposition}

\begin{proof}
The underlying graph \(\operatorname{Sch}(F_n/H,S)\) of \(\widehat C\)
contains \(C\), hence every \(X_k\). Since \(C\) is infinite,
\([F_n:H]=\infty\).

Assume \textup{(3.2)} and suppose that a nontrivial element fixes two
distinct vertices of \(\widehat C\). Write its reduced word as
\(rur^{-1}\), with \(u\) cyclically reduced. Moving both vertices
along \(r\) gives distinct vertices \(x,y\) at which reading \(u\)
gives closed paths \(P,Q\), respectively. Since \(u\) is cyclically
reduced, both paths are nonbacktracking. If either
path entered an attached tree, its incoming and outgoing edges at
a vertex farthest from \(C\) would be reverses of each other.
Thus \(P\) and \(Q\) lie in \(C\).

If \(P\) uses no ray edge, it lies in some \(X_k\), and we take
\(p=P\). Otherwise, \(P\) visits at least two of the \(X_i\), since
the degree-one vertex \(o_0\) cannot occur on a
nonbacktracking closed path. Choose \(k\) to be the smallest or
largest index of an \(X_i\) visited by \(P\), with \(x\notin X_k\).
By this choice, \(P\) uses only one ray edge incident to \(X_k\).
Since \(P\) starts and ends outside \(X_k\), its first entry and
subsequent exit both occur along this edge. Let \(p\) be the segment
between them. It lies in \(X_k\), starts and ends at \(o_k\), and
is nonempty by nonbacktracking. In either case, \(p\) is a nonempty
closed nonbacktracking path in \(X_k\), so it contains a cycle and
\(|p|\ge g_k\).

Let \(w\) be the label of the initial segment of \(P\) preceding
\(p\), and let \(q\) be the corresponding segment of \(Q\).
The paths \(p\) and \(q\) have the same label, and all its letters
belong to \(\mathcal A^{\pm1}\), so \(q\) lies in some \(X_m\).
Condition \textup{(3.2)} gives \(p=q\), contradicting the fact that
their starting vertices \(x\cdot w\) and \(y\cdot w\) are distinct.
Thus every nonidentity element fixes at most one coset, and \(H\)
is malnormal in \(F_n\).
\end{proof}

The following is the large-girth obstruction; compare \cite[Sections~2--3]{Willett}.

\begin{proposition}\label{prop:boundary}
Let $X$ be a bounded-degree graph containing finite simple $d$-regular subgraphs $X_k$, for a fixed $d\geq3$, with $\girth(X_k)\to\infty$. Then $X$ is not uniformly locally amenable.
\end{proposition}

\begin{proof}
Given $M\geq1$, choose $k$ with $\girth(X_k)>M$. Let $Y$ be the subgraph of $X$ induced by $V(X_k)$. For every nonempty $U\subseteq V(Y)$ with $|U|\leq M$, the subgraph of $X_k$ induced by $U$ is a forest. Since $X_k$ is $d$-regular,
\begin{equation}\label{eq:forest}
|\partial_Y^eU|\geq|\partial_{X_k}^eU|\geq d|U|-2(|U|-1)\geq(d-2)|U|.
\end{equation}
Hence $X$ is not uniformly locally amenable.
\end{proof}

\begin{proof}[Proof of Theorem~\ref{thm:main}]
By Erd\H{o}s--Sachs \cite[Part~I and Part~II(A), p.~254]{ErdosSachs}, there is a sequence of $3$-regular graphs $X_k$ such that $g_k=\girth(X_k)\to\infty$ and $\diam(X_k)\leq g_k$. Osajda's theorem \cite[Theorem~2.7]{Osajda}, with $\lambda=1/6$, then gives reduced labellings of the $X_k$ by a common finite alphabet satisfying \eqref{eq:unique-path}.

Apply the preceding construction to these labelled graphs, obtaining $F_n$ and the subgroup $H$ defined in \eqref{eq:subgroup-definition}. Proposition~\ref{prop:subgroup} gives infinite index and malnormality.

Since $G$ is ICC, it has no nontrivial finite normal subgroup. By \cite[Theorem~6.14 and Proposition~4.33]{DGO}, $G$ contains a malnormal copy of the free group $F_n$. Thus $H<F_n<G$ is malnormal in $G$, also with infinite index.

Give the two-point probability space $X_0$ the uniform measure $\mu$ and trivial $H$-action. Since $L(G)$ is solid, and solidity passes to von Neumann subalgebras and finite direct sums, $L(H)$ and $L^\infty(X_0,\mu)\rtimes H\cong L(H)\oplus L(H)$ are solid. Since $H<G$ is malnormal, Drimbe's theorem \cite[Theorem~C]{Drimbe} shows that $L^\infty(X_0^{G/H},\mu^{G/H})\rtimes G\cong L(\Gamma)$ is solid.

The Schreier graph $\operatorname{Sch}(F_n/H,S)$ contains the subgraphs $X_k$ of increasing girth. Proposition~\ref{prop:boundary} shows that it is not uniformly locally amenable, so Theorem~\ref{thm:biexact-criterion} implies that $\Lambda=(\mathbb Z/2\mathbb Z)^{(F_n/H)}\rtimes F_n$ is not biexact. Since $\Lambda$ is a subgroup of $\Gamma$ and biexactness passes to subgroups, we know $\Gamma$ is not biexact.

Also notice that $\Gamma$ is ICC since $G$ is ICC and $[G:H]=\infty$, it is exact since group extension preserves exactness.
\end{proof}

\Needspace{12\baselineskip}
\section{Nonexact groups with solid group von Neumann algebras}\label{sec:nonexact}\label{sec:solidity}
We prove Theorem~\ref{thm:nonexact} using the Magnus embedding and
Chifan--Ioana's theorem on Bernoulli crossed products.
We recall Popa's powerful intertwining-by-bimodules technique,
a central tool in deformation/rigidity theory
\cite[Appendix]{PopaBetti}
\cite[Theorem~2.1 and Corollary~2.3]{PopaStrongRigidity}.
Let $(M,\tau)$ be a finite tracial von Neumann algebra,
let $N\subset M$ be a unital von Neumann subalgebra,
and let $P\subset pMp$ with $1_P=p$.
We write $P\prec_M N$, and say that a corner of $P$ embeds
into $N$ inside $M$, denote as $P\prec_M N$ if the following equivalent conditions hold:
\begin{enumerate}
\item[(i)]
There exist nonzero projections $e\in P$ and $f\in N$,
a normal unital $*$-homomorphism
$\theta:ePe\to fNf$, and a nonzero partial isometry
$v\in eMf$ such that
\[
xv=v\theta(x)\qquad(x\in ePe).
\]

\item[(ii)]
There is no sequence $u_n\in\mathcal U(P)$ such that
\[
\|E_N(xu_ny)\|_2\longrightarrow0
\qquad(x,y\in M),
\]
where $E_N:M\to N$ is the $\tau$-preserving conditional expectation.
\end{enumerate}

Let $\Sigma=F_d/R$ be a finitely generated nonexact group, where
$F_d=\langle x_1,\ldots,x_d\rangle$.
Write $\pi:F_d\to\Sigma$ for the quotient map, put $s_i=\pi(x_i)$,
and let $\Gamma=F_d/[R,R]$.

Let $X$ be the Cayley graph of $\Sigma$, with  oriented
edge $(h,i)$ from $h$ to $hs_i$ for each $h\in\Sigma$ and
$1\leq i\leq d$,
Its group of $1$-chains is $B=\mathbb Z^{(\Sigma\times\{1,\ldots,d\})}$, with boundary map
\[
\partial:B\longrightarrow\mathbb Z^{(\Sigma)},
\qquad
\partial\delta_{(h,i)}=\delta_{hs_i}-\delta_h.
\]
The action of $\Sigma$ on $B$ is given by
$g\delta_{(h,i)}=\delta_{(gh,i)}$, and $\partial$ is
$\Sigma$-equivariant.

For $w\in F_d$, let $c(w)\in B$ be the 1-chain of the
path starting at $e$ and labelled by $w$. It is easy to verify that
\[
\Phi:F_d\longrightarrow B\rtimes\Sigma,
\qquad
\Phi(w)=(c(w),\pi(w)),
\]
is a homomorphism, with
$\Phi(x_i)=(\delta_{(e,i)},s_i)$.

Identify $\pi_1(X,e)$ with $R$, the canonical identification $R/[R,R]\cong H_1(X;\mathbb Z)$
sends $r[R,R]$ to its edge chain $c(r)$.
Thus $\ker\Phi=\ker(c|_R)=[R,R]$.
We therefore obtain the Magnus embedding \cite{Magnus,Sale}
\begin{equation}
\Gamma\hookrightarrow
\Omega=B\rtimes\Sigma\cong\mathbb Z^d\wr\Sigma,
\qquad
x_i[R,R]\longmapsto(\delta_{(e,i)},s_i).
\end{equation}

For any word $w\in F_d$, we have
$\partial c(w)=\delta_{\pi(w)}-\delta_e$.
Hence, for $(b,g)\in \Gamma$, we know
\begin{equation}\label{eq:chain-boundary}
\partial b=\delta_g-\delta_e.
\end{equation}

\begin{proposition}\label{prop:magnus-intersections}
$\Gamma\cap w\Sigma w^{-1}=\{e\}$ for all $w\in\Omega$.
Hence $L(\Gamma)$ is solid.
\end{proposition}

\begin{proof}
Every conjugate of $\Sigma$ in $\Omega$ has the form
$c\Sigma c^{-1}=\{(c-gc,g)\mid g\in\Sigma\}$ for some
$c\in\mathbb Z^{(\Sigma\times\{1,\ldots,d\})}$.
If $(c-gc,g)\in\Gamma$, we define $f_c=\delta_e+\partial c$, then $\sum_{h\in\Sigma}f_c(h)=1$ and \eqref{eq:chain-boundary} gives $g f_c=f_c$.

The stabilizer $S_c=\{s\in\Sigma\mid sf_c=f_c\}$ of $f_c$ is finite, since it preserves its finite support under left translation.
Every $S_c$-orbit in $\Sigma$ has $|S_c|$ elements, so
$|S_c|$ divides the integer $\sum_h f_c(h)=1$.
Thus $S_c=\{e\}$ and $g=e$, which means $\Gamma\cap w\Sigma w^{-1}=\{e\}$.

Put $N=L(\Gamma)$, $M=L(\Omega)$, and $D=L(\Sigma)$.
Let $A\subset N$ be diffuse.
Choose unitaries $u_n\in\mathcal U(A)$ converging weakly to zero.
For $s,t\in\Omega$, the intersection assertion implies that
$\Gamma\cap s^{-1}\Sigma t^{-1}$ contains at most one element.
Consequently, $\|E_D(u_su_nu_t)\|_2\to0$.
Fourier approximation gives
\[
\|E_D(xu_ny)\|_2\longrightarrow0\qquad(x,y\in M).
\]
In particular, $A\nprec_M D$.

\Needspace{8\baselineskip}
Suppose that $P=A'\cap N$ is nonamenable.
Choose a nonzero projection $z\in\mathcal Z(P)$ such that
$Pz$ has no amenable direct summand.
Since
\[
M=L(\mathbb Z^d)^{\bar\otimes\Sigma}\rtimes\Sigma
\]
has amenable base, Chifan--Ioana's
\cite[Theorem~2(i)]{ChifanIoana}, applied to $Pz\subset zMz$,
gives a nonzero partial isometry $v\in M$ such that
\[
v^*v\in(Az)'\cap zMz,\qquad vAzv^*\subset D.
\]
As $v=vz$ and $z$ commutes with $A$, we have
$vu_nv^*=v(u_nz)v^*\in D$. Hence
\[
0<\|vv^*\|_2
=\|vu_nv^*\|_2
=\|E_D(vu_nv^*)\|_2\longrightarrow0,
\]
a contradiction. Thus $A'\cap N$ is amenable, proving that
$L(\Gamma)$ is solid.
\end{proof}

\begin{proof}[Proof of Theorem~\ref{thm:nonexact}]
Proposition~\ref{prop:magnus-intersections} gives solidity. Also notice that $\Gamma/(R/[R,R])\cong \Sigma$, so we know $\Gamma$ is not exact when $\Sigma$ is not. Since exactness passes to the quotients of amenable normal subgroups by \cite[Theorem~2]{Nowak}.

Now we prove that $\Gamma$ is ICC. We first claim that the group $\Gamma$ is torsion-free. Indeed, suppose that
$f^m\in[R,R]$ for some $f\in F_d$, put
$H=\langle R,f\rangle$. Since $H$ is free, its abelianization
is torsion-free, so $f\in[H,H]\subset R$, Since $R$ is also free,
$f^m\in[R,R]$ now implies $f\in[R,R]$. Suppose $h\in\Gamma$ is a non trivial element with finite conjugacy class, then $C_\Gamma(h)$ would have finite index. Since $h$ has infinite order, solidity tells us $C_\Gamma(h)$ is amenable, which implies that $\Gamma$ is amenable, a contradiction to the fact that $\Gamma$ is not exact. Therefore $\Gamma$ is ICC.
\end{proof}

\begin{remark}\label{rem:exact-input}
If $\Sigma$ is exact,then $\Gamma$ is automatically biexact. Indeed, if $\Sigma$ is exact, $\Z^d\wr \Sigma$ is biexact relative to $\Sigma$ by \cite[Lemma~21]{Sako}. By Proposition~\ref{prop:magnus-intersections}, every $\Sigma$-small subset of $\Z^d\wr \Sigma$ meets $\Gamma$ finitely. Restrict a relative biexactness map to $\Gamma$ and push its values along a left $\Gamma$-equivariant map $\Z^d\wr \Sigma\to\Gamma$ will give a biexactness map for $\Gamma$. Thus $\Sigma$ is exact if and only if $\Gamma$ is biexact.
\end{remark}

\end{document}